\documentclass[11pt,letterpaper]{article}
\usepackage[margin=1.15in]{geometry}
\usepackage{graphicx}
\usepackage{lmodern}
\usepackage{amsmath,amssymb,amsthm,booktabs}
\usepackage[nopatch=footnote]{microtype}
\usepackage{placeins}
\usepackage[hidelinks]{hyperref}
\hypersetup{pdftitle={The maximum crossing number can decrease under edge addition},
            pdfauthor={Alex Newcombe}}

\newtheorem{theorem}{Theorem}
\newtheorem{lemma}[theorem]{Lemma}
\newtheorem{proposition}[theorem]{Proposition}
\newcommand{\mc}{\operatorname{maxcr}}
\newcommand{\av}{\mathop{\mathbb E}\nolimits}

\title{The maximum crossing number\\can decrease under edge addition}
\author{Alex Newcombe\\[3pt]
\small College of Science and Engineering, Flinders University, Adelaide, Australia\\
\small \href{mailto:alex.newcombe@flinders.edu.au}{\texttt{alex.newcombe@flinders.edu.au}}}
\date{}
\begin{document}
\maketitle
\vspace{-1.6em}
\enlargethispage{.3\baselineskip}

\begin{abstract}
Adding an edge to a simple graph can decrease its maximum crossing number. This answers the Subgraph Problem posed by Ringeisen, Stueckle and Piazza in 1991. For arbitrarily large \(n\), we prove the existence of an \(n\)-vertex graph in which adding a single edge decreases the maximum crossing number by \(\Omega(n^{2+1/50})\). We first assign weights to the ten edges of a graph on seven vertices and score each crossing by the product of the two edge weights. The graph admits a drawing of total score \(8160\), whereas every good drawing of the complete graph on the same vertices scores at most \(8153\) on the original ten edges. We then realise the weighted gap in simple graphs by randomly sampling the edges of a blow-up. In this construction, adding \(o(n^2)\) edges decreases the maximum crossing number by \(\Theta(n^4)\).
\end{abstract}

{\footnotesize\noindent\textbf{Keywords.} Maximum crossing number, Graph drawing, Subgraph problem,
Rotation systems, Random blow-ups.\par}

\medskip
\noindent\textbf{Preliminary version.} I am still checking the proof in detail. I particularly welcome comments on the technical details in Lemma~\ref{lem:replace}.

% JCTB numbers the references alphabetically. Keep these keys in author
% order when adding references with Elsevier's citation-order style.
\nocite{archdeacon1996,archdeacon2009,asiri2026,hoeffding,kyncl,rsp,schaefer}

\section{Introduction}
A \emph{good drawing} of a finite simple graph places vertices at distinct points of the plane and represents edges by simple arcs. The interior of an edge avoids the vertices. Two edges meet at most once, including a shared endpoint. Interior intersections are proper crossings, as opposed to a tangential touching but not crossing, and no three edges cross at the same point. We may equivalently draw on the sphere. Write \(\mc(G)\) for the maximum number of crossings over all good drawings of \(G\).

Ringeisen, Stueckle and Piazza~\cite{rsp} asked whether every subgraph \(H\) of a graph \(G\) satisfies \(\mc(H)\leq\mc(G)\). Archdeacon~\cite{archdeacon1996,archdeacon2009} subsequently conjectured an affirmative answer, as recorded by Schaefer~\cite[p.~75]{schaefer}. The inequality follows if just one good drawing of \(H\) with \(\mc(H)\) crossings extends to a good drawing of \(G\). Even if no such drawing extends, crossings in a different drawing involving the added edges may compensate for those lost among the edges of \(H\). Our result is the following.

\begin{theorem}\label{thm:main}
For every sufficiently large integer \(k\), there are simple graphs \(H_k\subset G_k\), both with \(7k\) vertices, such that
\[
 |E(G_k)\setminus E(H_k)|\leq 12k^{\,2-1/50},
 \qquad
 \mc(H_k)-\mc(G_k)\geq k^4/200 .
\]
In particular, for arbitrarily large \(n\) there is an \(n\)-vertex graph \(J\) and a nonedge \(e\) such that
\(\mc(J)-\mc(J+e)=\Omega(n^{\,2+1/50})\).
\end{theorem}

In the first part of the proof, we give ten edges of \(K_7\) positive weights and the other eleven edges weight zero. The zero-weight edges impose restrictions on the cyclic orders at the vertices even though they contribute nothing when summing weights. Deleting them makes a particular pattern of crossings possible, increasing the total weight. Asiri et al.~\cite[Section~2]{asiri2026} use a similar idea in the binary-weighted capacity-constrained crossing number problem. There, each pair of independent edges is assigned weight zero or one. Only crossing pairs of weight one count towards the minimum, but a good drawing of the entire graph is still required.

To transfer this weighted gap to unweighted graphs, we replace each vertex of \(K_7\) by a set of \(k\) vertices. For an edge of weight \(w\), we include each possible edge between the corresponding sets independently with probability \(w/32\). This gives \(H_k\). To obtain \(G_k\), we repeat the process for the eleven pairs of sets corresponding to zero weights, but this time with probability \(k^{-1/50}\). The challenge is to show that the added edges force a greater loss of crossings than they contribute.

Our construction does not settle the question for induced subgraphs, since \(H_k\) contains every vertex of \(G_k\) but omits some of its edges. Any induced subgraph can be obtained by deleting vertices one at a time, so a next question to ask is whether deleting a single vertex can increase the maximum crossing number.

\section{Weighted drawings}\label{sec:weighted}
\begin{figure}[!htbp]
\centering
\includegraphics[width=.73\linewidth]{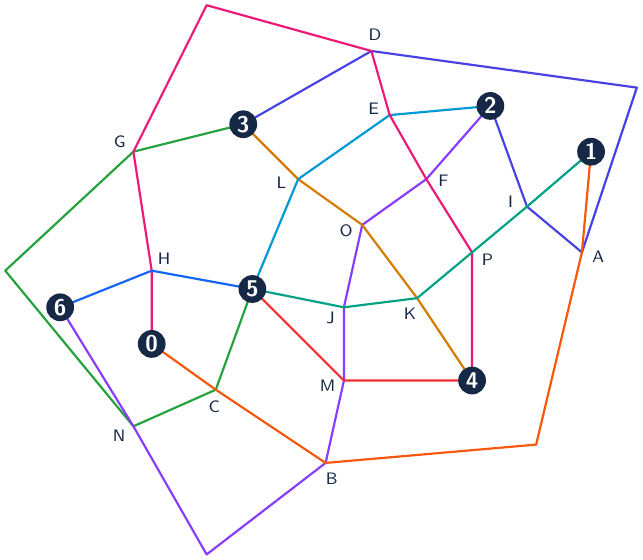}
\caption{The weighted graph \(F\). Numbered circles mark vertices and letters mark the sixteen crossings.}\label{fig:weighted}
\end{figure}

Let \(G\) be a graph with nonnegative edge weights \(w=(w_e)_{e\in E(G)}\), and let \(D\) be a good drawing of \(G\). If two edges \(e\) and \(f\) cross in \(D\), we define the \emph{weight of the crossing} to be \(w_e w_f\). The \emph{score} \(S_w(D)\) of \(D\) is the sum of the weights of its crossings. We write \(W(G,w)\) for the maximum score over all good drawings of \(G\). Thus
\[
 S_w(D)=\sum_{\{e,f\}\text{ crossing in }D} w_e w_f,
 \qquad W(G,w)=\max_{D\text{ a good drawing of }G} S_w(D).
\]
We first consider the graph \(F\) on vertices \(0,\ldots,6\) with the ten weighted edges in Table~\ref{tab:edges}. Figure~\ref{fig:weighted} shows a good drawing of \(F\).

\begin{table}[htbp]
\centering
\caption{Weights and crossing orders in Figure~\ref{fig:weighted}, read from the smaller endpoint.}\label{tab:edges}
\small
\setlength{\tabcolsep}{4pt}
\begin{tabular}{@{}c r l @{\qquad\qquad} c r l@{}}
\toprule
Edge & Weight & Crossings & Edge & Weight & Crossings\\
\midrule
\(01\)&1& \(C\,B\,A\)       & \(26\)&32& \(F\,O\,J\,M\,B\,N\)\\
\(04\)&32& \(H\,G\,D\,E\,F\,P\)& \(34\)&8& \(L\,O\,K\)\\
\(15\)&32& \(I\,P\,K\,J\)      & \(35\)&32& \(G\,N\,C\)\\
\(23\)&32& \(I\,A\,D\)        & \(45\)&1& \(M\)\\
\(25\)&8& \(E\,L\)           & \(56\)&1& \(H\)\\
\bottomrule
\end{tabular}
\end{table}

For example, crossing \(A\) occurs between edges \(01\) and \(23\), and therefore has weight \(1\cdot32=32\). The drawing has seven crossings of weight \(1024\), three of weight \(256\), one of weight \(64\) and five of weight \(32\). Thus
\begin{equation}\label{eq:lower}
 W(F,w)\ \geq\ 7\cdot1024+3\cdot256+64+5\cdot32=8160.
\end{equation}
Lemma~\ref{lem:sign} and Proposition~\ref{prop:weighted} show that the thirteen crossings \(A,\ldots,M\) cannot coexist in a good drawing of \(K_7\), and that extra crossings cannot compensate for the loss in score.

For distinct neighbours \(x,y,z\) of \(v\), let \(r_v(xyz)=+1\) if, turning counterclockwise at \(v\) from \(vx\), we meet \(vy\) before \(vz\), and \(-1\) otherwise. Cyclically shifting a triple preserves its sign. If \(ab\) crosses \(cd\) in a good drawing of a complete graph, then
\begin{equation}\label{eq:rule}
 r_a(bcd)=r_b(adc)=r_c(dba)=r_d(cab).
\end{equation}
The crossing is unique in this \(K_4\), since any two distinct perfect matchings form a four-cycle and a good drawing of a four-cycle has at most one crossing. The four remaining edges form the simple cycle \(adbc\). The two diagonals lie on the same side of this cycle since they cross. Thus, up to a reversal, the three neighbours at each vertex occur in their order around \(adbc\), giving~\eqref{eq:rule}.

\begin{lemma}\label{lem:sign}
No good drawing of \(K_7\) contains all the crossings \(A,\ldots,M\) of Figure~\ref{fig:weighted}.
\end{lemma}
\begin{proof}
Suppose all thirteen crossings occur. Let each letter denote the common sign in~\eqref{eq:rule} for the crossing as written in Table~\ref{tab:signs}. For example, \(C=r_3(510)=r_5(301)\). Reflecting the drawing negates all signs.

\begin{table}[!htbp]
\centering
\caption{An entry \(xyz\) in column \(v\) means that the letter in that row equals \(r_v(xyz)\).}\label{tab:signs}
\small
\setlength{\tabcolsep}{6pt}
\begin{tabular}{@{}c c ccccc@{}}
\toprule
Sign & Crossing & \(2\) & \(3\) & \(4\) & \(5\) & \(6\)\\
\midrule
\(A\)& \(01\times23\)&310&201&&&\\
\(B\)& \(01\times26\)&610&&&&201\\
\(C\)& \(01\times35\)&&510&&301&\\
\(D\)& \(04\times23\)&340&204&032&&\\
\(E\)& \(04\times25\)&540&&052&204&\\
\(F\)& \(04\times26\)&640&&062&&204\\
\(G\)& \(04\times35\)&&540&053&304&\\
\(H\)& \(04\times56\)&&&065&640&504\\
\(I\)& \(15\times23\)&351&215&&132&\\
\(J\)& \(15\times26\)&651&&&162&215\\
\(K\)& \(15\times34\)&&451&315&143&\\
\(L\)& \(25\times34\)&534&452&325&243&\\
\(M\)& \(26\times45\)&645&&562&426&254\\
\bottomrule
\end{tabular}
\end{table}

First, \(C=G\). Otherwise, assume that \(C=+1\) and \(G=-1\), using a reflection is required. Then, at vertex \(3\), reading counterclockwise from \(35\), \(r_3(510)=+1\) puts \(1\) before \(0\) and \(r_3(540)=-1\) puts \(4\) after \(0\). The cyclic order is therefore \((5,1,0,4)\), so \(K=r_3(451)=+1\). At vertex \(5\), \(r_5(301)=+1\) and \(r_5(304)=-1\) give \((3,4,0,1)\), so \(K=r_5(143)=-1\), a contradiction, hence \(C=G\).

Similarly, if \(E=H\), we may assume that both are positive. Then, at vertex \(4\), the triples \(065\) and \(052\) give \((0,6,5,2)\), so \(M=r_4(562)=-1\). At vertex \(5\), cyclically shifting \(640\) and \(204\) to \(064\) and \(042\) gives \((0,6,4,2)\), so \(M=r_5(426)=+1\). Hence \(E=-H\).

In each row of Table~\ref{tab:triples}, every pair of labels that occurs belongs to exactly two triples. Fix the row for vertex \(v\) and keep the triples as written. If we swap two consecutive labels in the cyclic order of the neighbours of \(v\), then the triples containing both labels change sign. Thus in the row, either two signs change or none do. By repeated swaps we may therefore convert the cyclic order of neighbours of \(v\) into increasing counterclockwise order to evaluate the product. Although the individual signs in this increasing order may differ from those in the drawing, these products are the same. In this order a triple has sign \((-1)^t\), where \(t\) counts its inversions, that is, pairs of entries with the larger one first. For example, \(052,062,065,562\) have \(1,1,1,2\) inversions respectively, giving \(EFHM=(-1)^5=-1\).

\begin{table}[!htbp]
\centering
\caption{Triples in the order of the factors in each product, with total inversion counts.}\label{tab:triples}
\small
\setlength{\tabcolsep}{3pt}
\begin{tabular}{@{}c l c c@{}}
\toprule
Vertex & Triples & Inversions & Identity\\
\midrule
\(2\)& \(310,\ 610,\ 340,\ 640,\ 351,\ 651,\ 534,\ 645\)&20& \(ABDFIJLM=1\)\\
\(3\)& \(201,\ 510,\ 204,\ 540,\ 215,\ 452\)&12& \(ACDGIL=1\)\\
\(4\)& \(052,\ 062,\ 065,\ 562\)&5& \(EFHM=-1\)\\
\bottomrule
\end{tabular}
\end{table}

The third identity and \(E=-H\) give \(F=M\). Multiplying the first two identities gives \((BJ)(CG)(FM)=1\). As \(C=G\) and \(F=M\), we have \(B=J\). 

By reflection, assume that \(B=J=+1\). Then, at vertex \(2\), read counterclockwise from the edge \(26\). Since \(J=r_2(651)=+1\) and \(B=r_2(610)=+1\), we encounter \(5,1,0\) in that order. Since \(F=M\), we have \(r_2(640)=r_2(645)\), so \(4\) precedes both \(5\) and \(0\) or follows both. Either way the cyclic order is \((5,0,4)\), giving \(E=r_2(540)=-1\).

At vertex \(6\), read counterclockwise from the edge \(62\). Now \(B=r_6(201)=+1\) and \(J=r_6(215)=+1\) give the order \(0,1,5\). Again since \(F=M\), we have \(r_6(204)=r_6(254)\), so \(4\) precedes both \(0\) and \(5\) or follows both. Thus the cyclic order is \((0,5,4)\), giving \(H=r_6(504)=-1\), contrary to \(E=-H\).
\end{proof}

\begin{proposition}\label{prop:weighted}
Extend \(w\) to \(K_7\) by giving the eleven missing edges weight zero. Then \(W(K_7,w)\leq8153\).
\end{proposition}
\begin{proof}
Of the \(23\) independent edge pairs of \(F\), seven do not cross in Figure~\ref{fig:weighted}. Three of these seven pairs give the alternatives to \(L\), \(N\) and \(P\) listed in Table~\ref{tab:losses}. In each row the four edges form a four-cycle, so at most one of the two crossings can occur.

\begin{table}[htbp]
\centering
\caption{The three choices between crossings on the same four vertices.}\label{tab:losses}
\small
\begin{tabular}{@{}l r l r@{}}
\toprule
Crossing in Figure~\ref{fig:weighted} & Weight & Alternative & Weight\\
\midrule
\(25\times34\) (\(L\)) &64   & \(23\times45\)&32\\
\(26\times35\) (\(N\)) &1024 & \(23\times56\)&32\\
\(04\times15\) (\(P\)) &1024 & \(01\times45\)&1\\
\bottomrule
\end{tabular}
\end{table}

By Lemma~\ref{lem:sign}, every good drawing of \(K_7\) omits at least one of the thirteen crossings \(A,\ldots,M\). Of the three crossings \(L\), \(N\) and \(P\) in the first column of Table~\ref{tab:losses}, only \(L\) belongs to this set.

If \(L\) is missing, its alternative \(23\times45\) can recover at most \(32\) of its weight \(64\). If \(L\) is present, one of the other twelve crossings must be missing, and each of these has weight at least \(32\). In either case the loss is at least \(32\). The alternatives to \(N\) and \(P\) cannot offset this loss, since each requires giving up a crossing of weight \(1024\) for one of weight \(32\) or \(1\).

The remaining four non-crossing pairs \(34\times56\), \(01\times34\), \(01\times25\) and \(01\times56\) can add at most \(8+8+8+1=25\). Hence the score is at most \(8160-32+25=8153\).
\end{proof}

\FloatBarrier
\section{Realising edge weights by random blow-ups}
Let \(T\) be a fixed finite simple graph with at least one edge. For each edge \(e\) of \(T\), choose a probability \(0<p_e\leq1\), which may depend on \(k\).

To construct the random blow-up graph \(B_k(T,p)\), replace each vertex \(i\) of \(T\) by an independent set \(V_i=\{i_1,\ldots,i_k\}\). We call \(V_i\) a \emph{part} and its vertices \emph{clones} of \(i\). For each edge \(ij\) of \(T\), include each of the \(k^2\) possible edges between \(V_i\) and \(V_j\) with probability \(p_{ij}\). All these choices are independent. The edges included between \(V_i\) and \(V_j\) form the \emph{bundle} corresponding to \(ij\).

Every crossing in a good drawing of the blow-up involves four distinct clones. These clones need not belong to four distinct parts and there are three cases.
\begin{enumerate}
  \item \textbf{Four distinct parts.} The two crossing edges belong to bundles corresponding to two independent edges of \(T\).
  \item \textbf{Three distinct parts.} Two of the clones belong to the same part. The crossing edges belong to different bundles corresponding to two adjacent edges of \(T\).
  \item \textbf{Two distinct parts.} Both crossing edges join the same two parts and therefore belong to the same bundle.
\end{enumerate}

Only the first type of crossing has a counterpart in a good drawing of \(T\). To account for the additional crossings made possible by the blow-up, we define\phantomsection\label{def:L}
\[
 L(T,p)=\frac12\sum_{\substack{\{e,f\}\subseteq E(T)\\ e,f\text{ share a vertex}}}
              p_ep_f
       +\frac14\sum_{e\in E(T)}p_e^2.
\]
The first sum counts contributions from three parts and the second accounts for the two parts case. The coefficients will be derived from matching counts in the below.

\begin{samepage}
\begin{theorem}\label{thm:blow}
Put \(\delta_k=k^{-6/25}\) and suppose that
\[
 \frac{\delta_k}{\prod_{e\in E(T)}p_e}\longrightarrow 0.
\]
Then, with probability tending to one,
\begin{equation}\label{eq:blow}
 \frac{\mc(B_k(T,p))}{k^4}=W(T,p)+L(T,p)+o(1).
\end{equation}
\end{theorem}
\end{samepage}

\subsection{Two-star matrices}

In this subsection we derive an estimate that we will use to prove both the lower and upper bounds in Theorem~\ref{thm:blow}.

For each bundle \(ij\) we consider the family \(\mathcal M_k\) of \(k\times k\) zero-one matrices. We also use the \(k\times k\) adjacency matrix \(A_{ij}\) of the bundle. In both of these, the rows are indexed by the clones in \(V_i\) and the columns by the clones in \(V_j\).

We introduce two auxiliary vertices \(u\) and \(v\) solely to describe these matrices. They serve as the centres of two vertex-disjoint stars with leaves labelled by \(U\subseteq V_i\) and \(V\subseteq V_j\), respectively. Each good drawing of the two stars gives a \emph{two-star matrix} \(M\), where \(M(x,y)=1\) if both spokes \(ux\) and \(vy\) are present and cross, and \(M(x,y)=0\) otherwise. A missing spoke gives a zero row or column, leaving the matrix of size \(k\times k\).

Let \(\mathcal M_k\) consist of all such two-star matrices. Setting any rows or columns to zero preserves membership in \(\mathcal M_k\). In particular, \(\mathcal M_k\) contains every \emph{rectangle indicator} \(R_{U,V}\), with ones precisely on \(U\times V\). To confirm this, if we place \(u\), then \(v\), then the leaves in \(U\), then those in \(V\) around a circle, the chords \(ux\) and \(vy\) cross for every \((x,y)\in U\times V\).

\begin{lemma}\label{lem:disc}
With probability tending to one, the sampled blow-up has the following property. For any \(ij\in E(T)\) and any \(M\in\mathcal M_k\), we have
\[
 \left|\frac{1}{k^2}\sum_{x\in V_i,\ y\in V_j}
      (A_{ij}(x,y)-p_{ij})M(x,y)\right|\leq \delta_k,
      \qquad \delta_k=k^{-6/25}.
\]
\end{lemma}
\begin{proof}
Fix a bundle \(ij\) and a matrix \(M\) before sampling. If \(M\) has \(s\) ones, the sum before division by \(k^2\) is \(N-sp_{ij}\), where \(N\) counts the sampled edges in these positions. Thus \(N\) is binomial with mean \(sp_{ij}\). For \(s=0\) the bound is automatic. Otherwise, applying Hoeffding's inequality~\cite[Theorem~1]{hoeffding} to both tails and using \(s\leq k^2\) gives
\[
 \Pr\bigl(|N-\av N|>k^2\delta_k\bigr)
 \leq 2\exp\!\left(-\frac{2k^4\delta_k^2}{s}\right)
 \leq 2\exp(-2k^2\delta_k^2).
\]

To count the matrices in \(\mathcal M_k\), first fix two arbitrary distinct centres \(u,v\) and nonempty sets of leaf labels \(U\subseteq V_i\) and \(V\subseteq V_j\). We consider all good drawings of the same labelled graph, consisting of the spokes \(ux\) for \(x\in U\) and \(vy\) for \(y\in V\). Two drawings are \emph{weakly isomorphic} if exactly the same pairs of labelled edges cross. Since spokes of the same star cannot cross, the crossing pairs are precisely the pairs \(\{ux,vy\}\) for which \(M(x,y)=1\). Thus two drawings give the same matrix if and only if they are weakly isomorphic.

This graph has \(m=|U|+|V|\leq 2k\) edges, \(n=m+2\) vertices and no isolated vertices. Since \(m<n^{3/2}\), Kyn\v{c}l's enumeration theorem~\cite[Theorem~2]{kyncl} gives at most \(2^{O(m\sqrt n\log n)}\) weak isomorphism classes for these fixed leaf sets. There are \(2^{2k}\) choices of \(U,V\) in total, and if either set is empty then we get a zero matrix. Thus
\[
 |\mathcal M_k|\leq 2^{2k}\exp(C_0 k^{3/2}\log k)
 \leq \exp(Ck^{3/2}\log k)
\]
for some constants \(C_0,C\) and all sufficiently large \(k\).

Let \(\mathcal E\) be the event that the absolute value in the lemma statement exceeds \(\delta_k\) for at least one choice of \(ij\in E(T)\) and \(M\in\mathcal M_k\). Taking a union bound over all \(|E(T)|\,|\mathcal M_k|\) choices gives
\[
\begin{aligned}
 \Pr(\mathcal E)
 &\leq \sum_{ij \in E(T)} \sum_{M \in \mathcal M_k} 2 \exp(-2k^2 \delta_k^2 )\\ 
 &\leq 2|E(T)|\,|\mathcal M_k|\exp(-2k^2\delta_k^2)\\
 &\leq 2|E(T)|\exp\!\bigl(Ck^{3/2}\log k-2k^{38/25}\bigr)=o(1),
\end{aligned}
\]
since \(k^2\delta_k^2=k^{38/25}\) and \(k^{3/2}\log k\,/\,k^{38/25}=(\log k)/k^{1/50}\to0\). The family \(\mathcal M_k\) is fixed before sampling, so the estimate also covers matrices chosen after the graph is known.
\end{proof}

By Lemma~\ref{lem:disc}, it suffices to prove both bounds in Theorem~\ref{thm:blow} for any realisation \(B\) of the blow-up satisfying the estimate for all bundles and all \(M\in\mathcal M_k\). Fix such a \(B\) for the rest of the proof.

\subsection{The lower bound in Theorem~\ref{thm:blow}}

To draw \(B\), we first draw the \emph{full blow-up} of \(T\), which has the same parts as \(B\) and all \(k^2\) possible edges in each bundle. We will show by averaging that we can label the clones within each part so that enough crossings remain after we delete the edges absent from \(B\).

To construct the full drawing, start with a drawing of \(T\) attaining \(W(T,p)\) and replace the original vertices one at a time.

\begin{figure}[!htbp]
\centering
\includegraphics[width=.79\linewidth]{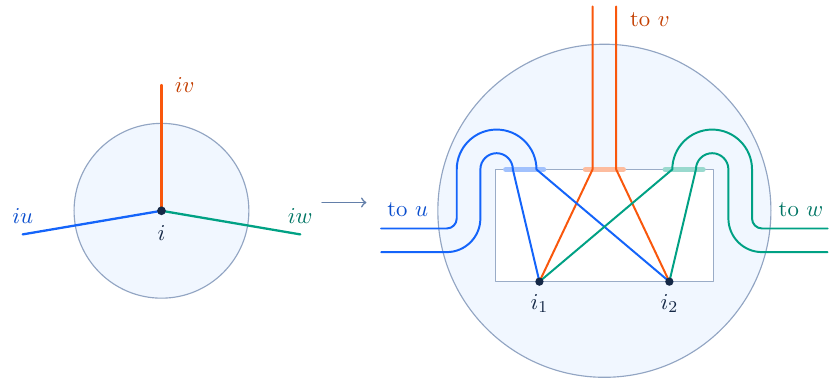}
\caption{Replacing \(i\) by two clones. The exits for \(u\) precede those for \(v\), so \(i_2u\) crosses \(i_1v\). The neighbours \(u,v,w\) may themselves be clones from earlier steps.}\label{fig:disc}
\end{figure}

To replace vertex \(i\), take a disc meeting the drawing only in short initial segments of the edges at \(i\). Draw a rectangle inside the disc (Figure~\ref{fig:disc}). Place \(i_1,\ldots,i_k\) from left to right along the lower side. For each current neighbour \(u\) of \(i\), reserve a block of \(k\) exits on the upper side. Arrange the blocks from left to right in the clockwise order of the edges at \(i\). Join \(i_a\) by straight segments to the \(a\)-th exit of every block. Note that this means one part from an already replaced vertex can form multiple blocks.

Since the blocks follow the cyclic order at \(i\), the strands from the exits can be continued to the boundary of the disc without crossing. From there, run the \(k\) strands for \(u\) side by side along the old edge \(iu\), meeting only at \(u\) in the sector formerly occupied by \(iu\). Use a narrow strip along \(iu\) meeting other edges away from its endpoints only at the old crossings. At each such crossing all \(k\) strands cross the other edge once. In particular, strands from distinct blocks do not cross one another outside the disc, since their old edges were adjacent.

Inside the rectangle, two strands cross precisely when their distinct starting points and exits occur in opposite orders. This never happens within one block. Thus each step preserves goodness of the drawing, allowing for small perturbations to avoid any triple crossings.

Each original crossing gives \(k^4\) crossings between the corresponding bundles. For the other two types, take two distinct clones in \(V_i\) and two distinct vertices in \(V_j,V_\ell\), where \(ij,i\ell\in E(T)\). Exactly one of the two matchings between these pairs crosses. If \(j\ne\ell\), this is decided when we replace \(i\), since later steps preserve crossings and noncrossings of independent edges. If \(j=\ell\), then the crossing is decided when we replace the second of \(i,j\).

\begin{proof}[Proof of the lower bound]
Let \(D_0\) be the drawing of \(T\) used to construct the full blow-up. Let \(d_e\) be the number of edges in the bundle of \(B\) that corresponds to \(e \in E(T)\), divided by \(k^2\). Write \(d=(d_e)_{e\in E(T)}\) for these bundle densities.

\smallskip

First, we count independent edges. For \(e,f\in E(T)\), possibly equal, let \(N_{ef}\) count the ordered pairs of independent edges of \(B\) with the first edge in bundle \(e\) and the second in bundle \(f\). There are \((k^2d_e)(k^2d_f)\) choices. For each of at most \(k^2\) choices of the first edge, removing the pairs that share a clone excludes at most \(k\) choices of the second edge at each endpoint. Thus
\[
 0\leq k^4d_ed_f-N_{ef}\leq 2k^3.
\]
Dividing by \(k^4\) gives \(N_{ef}/k^4=d_ed_f+O(k^{-1})\).

\smallskip
Next, we average over labellings. Permute the clone labels independently and uniformly within each part of the full blow-up drawing, then retain exactly the edges of \(B\). We will average over these permutations. Let \(C\) be the number of crossings in the resulting drawing of \(B\).

Each original crossing of \(e,f\) contributes exactly \(N_{ef}=k^4d_ed_f\) crossings. For an independent pair of edges from adjacent bundles or from one bundle, exchanging the two labels in a shared part interchanges the two corresponding matchings. Exactly one of these labellings crosses, so the pair crosses with probability \(1/2\).

The expected number of crossings between distinct adjacent bundles \(e,f\) is therefore \(N_{ef}/2\). Within a single bundle \(e\) it is \(N_{ee}/4\), since \(N_{ee}\) counts each independent pair in both orders. Summing over the three types of crossings gives
\[
 \av C
 =\sum_{\{e,f\}\text{ crossing in }D_0} N_{ef}
 +\frac12\sum_{\substack{\{e,f\}\subseteq E(T)\\ e,f\text{ share a vertex}}} N_{ef}
 +\frac14\sum_{e\in E(T)}N_{ee}.
\]
Divide by \(k^4\) and replace each \(N_{ef}/k^4\) by \(d_ed_f\). The first sum then gives \(S_d(D_0)\) and the other two give \(L(T,d)\) thus
\[
 \frac{\av C}{k^4}=S_d(D_0)+L(T,d)+O(k^{-1}).
\]

\smallskip
We now replace the observed bundle densities \(d\) by the corresponding sampling probabilities \(p=(p_e)_{e\in E(T)}\). For \(e=ij\), taking the all-ones matrix \(R_{V_i,V_j}\) in Lemma~\ref{lem:disc} gives \(|d_e-p_e|\leq\delta_k\). We have
\[
 |d_ed_f-p_ep_f|
 =|(d_e-p_e)d_f+p_e(d_f-p_f)|
 \leq |d_e-p_e|+|d_f-p_f|\leq 2\delta_k.
\]
and thus
\[
 \frac{\av C}{k^4}=S_p(D_0)+L(T,p)+O(k^{-1})+O(\delta_k).
\]
Both errors tend to zero, and \(S_p(D_0)=W(T,p)\). Some labelling attains at least the average number of crossings, so
\[
 \frac{\mc(B)}{k^4}\geq\frac{\av C}{k^4}=W(T,p)+L(T,p)+o(1).\qedhere
\]
\end{proof}

\subsection{Selecting clones and counting crossings}

For the upper bound, fix any good drawing \(D\) of \(B\). Restrict \(D\) to one clone chosen uniformly and independently from each part. Only crossings involving four distinct parts can survive, each with probability \(k^{-4}\). Their total number in \(D\) is therefore \(k^4\) times the expected number that survive.

To count the crossings involving two or three distinct parts, we use a fixed simple graph \(Q\) to specify which edges to look for among the chosen clones. The example above uses \(Q=T\), with \(i\) assigned to \(V_i\). For crossings involving two or three parts we use \(Q=K_{2,2}\).

In general, assign each vertex of \(Q\) to a part of \(B\), allowing possibly several vertices per part. For each edge \(g=rs\in E(Q)\) with \(r,s\) assigned to \(V_i,V_j\), respectively, require \(ij\in E(T)\) and put \(p_g=p_{ij}\). Within each part choose one clone per assigned vertex uniformly without replacement, independently across parts. We may assume \(k\geq 2|V(Q)|\).

The image of \(g=rs\) is the pair of clones chosen for \(r,s\). Let \(A_g\) indicate that this pair is an edge of \(B\). For independent edges \(a,b\) of \(Q\), let \(X_{ab}\) indicate that their images are present and cross in \(D\).

For \(R\subseteq E(Q)\), let
\[
 Z_R=\prod_{g\in R}A_g,\qquad P_R=\prod_{g\in R}p_g.
\]
If instead we had fixed the clones before sampling \(B\), then \(\Pr(Z_R=1)=P_R\) by independence. But for the actual process described above, the next lemma shows how close \(\Pr(Z_R=1)\) is to \(P_R\).

\begin{lemma}\label{lem:replace}
For every \(R\subseteq E(Q)\), the probability \(\Pr(Z_R=1)\) that all edges of \(R\) are present satisfies
\begin{equation}\label{eq:presence}
 \left|\Pr(Z_R=1)-P_R\right|\leq 4|R|\delta_k.
\end{equation}
Let \(a,b\in E(Q)\setminus R\) be independent edges. If we also require their images to cross, the joint probability satisfies
\begin{equation}\label{eq:replace}
 \left|\Pr(Z_R=1,\,X_{ab}=1)
       -\Pr(X_{ab}=1)P_R\right|\leq 4|R|\delta_k.
\end{equation}
\end{lemma}
\begin{proof}
We prove both estimates by replacing the indicators in \(Z_R\) by their sampling probabilities one at a time. Set \(Y=1\) for~\eqref{eq:presence} and \(Y=X_{ab}\) for~\eqref{eq:replace}. 

% In the second case we keep the crossing indicator throughout. An edge in \(R\) may share an endpoint with \(a\) or \(b\), so varying the clone at that endpoint can change \(X_{ab}\).

Order the edges of \(R\) as \(g_1,\ldots,g_t\), where \(t=|R|\). For \(0\leq h\leq t\), let
\[
 \mu_h=\av\!\left[
 Y\left(\prod_{\ell=1}^{h}p_{g_\ell}\right)
  \left(\prod_{\ell=h+1}^{t}A_{g_\ell}\right)
 \right],
\]
where the average is over the choice of clones and empty products equal one. To pass from \(\mu_{h-1}\) to \(\mu_h\), we just replace \(A_{g_h}\) by \(p_{g_h}\). We show that \(|\mu_h-\mu_{h-1}|\leq 4\delta_k\) at each step.

Let \(g=g_h\) have endpoints \(r,s\) and be assigned to bundle \(ij\). Fix all clone choices except those for \(r,s\). Since \(i\ne j\), their chosen clones \(x,y\) are independent and uniform on \(U\subseteq V_i\), \(V\subseteq V_j\), respectively. Each set has size at least \(k-|V(Q)|\geq k/2\).

For each possible assignment \(r\mapsto x,\ s\mapsto y\), the factor being replaced is \(A_g=A_{ij}(x,y)\). Put
\[
 c=\prod_{\ell=1}^{h-1}p_{g_\ell},
 \qquad
 M(x,y)=Y\prod_{\ell=h+1}^{t}A_{g_\ell}.
\]
Here \(c\) is the product of the probabilities already substituted, and \(M(x,y)\) will form the \(x,y\) entry of matrix \(M\), where \(M(x,y)=0\) outside \(U\times V\).

The product being averaged changes from \(cM(x,y)A_{ij}(x,y)\) to \(cM(x,y)p_{ij}\). Let \(\Delta\) be the conditional average before the replacement minus the conditional average afterwards. We average over all \(|U||V|\) assignments, including those with \(M(x,y)=0\). Since \(M\) is zero outside \(U\times V\), we can sum over the whole matrix to obtain
\[
\begin{aligned}
 \Delta
 &=\frac{1}{|U||V|}\sum_{x\in U,\,y\in V} cM(x,y)A_{ij}(x,y)
   -\frac{1}{|U||V|}\sum_{x\in U,\,y\in V} cM(x,y)p_{ij}\\
 &=\frac{c}{|U||V|}
 \sum_{x\in V_i,\,y\in V_j}(A_{ij}(x,y)-p_{ij})M(x,y).
\end{aligned}
\]
To apply Lemma~\ref{lem:disc} to this sum, we need to show that \(M\in\mathcal M_k\).

First, we claim that the pairs \((x,y)\in U\times V\) for which the images of \(g_{h+1},\ldots,g_t\) are all present in \(B\) form a rectangle.

If any edge from \(g_{h+1},\ldots,g_t\) joins two vertices whose fixed clones are nonadjacent in \(B\), the rectangle is empty. Otherwise, only edges incident with \(r\) or \(s\) impose restrictions. Also since \(Q\) is simple and \(rs=g_h\), none of \(g_{h+1},\ldots,g_t\) joins \(r\) to \(s\).

A remaining edge \(rz\) would require \(x\) to be adjacent to the fixed clone of \(z\), regardless of \(y\). Let \(U'\subseteq U\) be the set of choices of \(x\) satisfying all these requirements. Similarly, the edges \(sz\) restrict only \(y\), giving a set \(V'\subseteq V\). Any \(x\in U'\) can therefore be paired with any \(y\in V'\), giving exactly the rectangle \(U'\times V'\).

On this rectangle \(M(x,y)=Y\), and elsewhere \(M(x,y)=0\). For~\eqref{eq:presence}, \(Y=1\), so \(M=R_{U',V'}\). For~\eqref{eq:replace}, \(Y=X_{ab}\). The question now is whether the crossing indicator can depend on both \(x\) and \(y\).

If neither \(a\) nor \(b\) is incident with \(s\), changing \(y\) leaves both images unchanged. Hence \(X_{ab}\) is constant along each row of the rectangle. Similarly, if neither \(a\) nor \(b\) is incident with \(r\), \(X_{ab}\) is constant down each column. In either case \(M\) is again a rectangle indicator.

It remains to consider the case where \(r\) and \(s\) both occur among the endpoints of \(a\) and \(b\). They lie on different edges since \(rs\in R\) and \(a,b\notin R\). Interchanging \(a\) and \(b\) if necessary, write \(a=rr'\) and \(b=ss'\). Let \(u,v\) be the fixed clones of \(r',s'\), respectively.

The images of \(a\) and \(b\) are then \(ux\) and \(vy\). As \(x\) ranges over \(U'\) and \(y\) over \(V'\), the present edges \(ux\) and \(vy\) form two stars in \(D\) (Figure~\ref{fig:stars}). The centres \(u,v\) are distinct because \(a,b\) are independent. Both centres have already been chosen, so neither lies in \(U'\cup V'\).

For \((x,y)\in U'\times V'\), we have \(M(x,y)=X_{ab}\). Since the images of \(a\) and \(b\) are \(ux\) and \(vy\), respectively, \(M(x,y)=1\) precisely when these spokes are present and cross in \(D\). A missing spoke gives a zero row or column. Thus \(M\) is exactly the two-star matrix of this drawing.

\begin{figure}[!htbp]
\centering
\includegraphics[width=.40\linewidth]{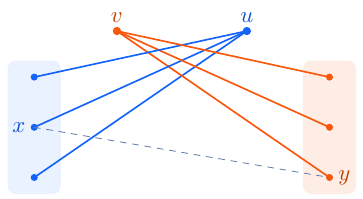}
\caption{For \(x\in U'\) and \(y\in V'\), the edges \(ux\) and \(vy\) cross, so \(M(x,y)=1\). The dashed line marks the pair \(xy\) whose presence is given by \(A_{ij}(x,y)\).}\label{fig:stars}
\end{figure}

Thus \(M\in\mathcal M_k\) in every case and Lemma~\ref{lem:disc} holds simultaneously for all such matrices. The absolute value of the sum defining \(\Delta\) is therefore at most \(k^2\delta_k\). Since \(c\leq 1\) and \(|U|,|V|\geq k/2\), we obtain
\[
 |\Delta|\leq\frac{c\,k^2\delta_k}{|U||V|}
 \leq\frac{k^2\delta_k}{(k/2)^2}=4\delta_k.
\]
Averaging \(\Delta\) over the choices of clones for all vertices of \(Q\) other than \(r,s\) gives \(\mu_{h-1}-\mu_h\). The bound holds for each of these choices, so \(|\mu_{h-1}-\mu_h|\leq 4\delta_k\).
% To see why, group the full clone assignments according to the choices for
% all vertices of \(Q\) other than \(r,s\). Each of the \(N\) groups has
% the same size, since the number of unused clones in each part depends
% only on how many vertices have already been assigned to that part.
% For group \(i\), let \(B_i\) and \(C_i\) be the averages over the choices
% for \(r,s\) before and after the replacement, respectively. Then
% \(\Delta_i=B_i-C_i\) is the value of \(\Delta\) for this group, and
% \(|\Delta_i|\leq 4\delta_k\). Averaging over the equally likely groups gives
% \(\mu_{h-1}=\frac1N\sum_{i=1}^N B_i\) and \(\mu_h=\frac1N\sum_{i=1}^N C_i\).
% Thus, by the triangle inequality,
% \[
%  |\mu_{h-1}-\mu_h|
%  =\left|\frac1N\sum_{i=1}^N(B_i-C_i)\right|
%  =\left|\frac1N\sum_{i=1}^N\Delta_i\right|
%  \leq\frac1N\sum_{i=1}^N|\Delta_i|
%  \leq 4\delta_k.
% \]

Before any replacements, \(\mu_0=\av[YZ_R]\). After all \(t\) replacements, \(\mu_t=P_R\av Y\). Adding the differences between successive averages gives
\[
 \left|\av[YZ_R]-P_R\av Y\right|
 =\left|\sum_{h=1}^t(\mu_{h-1}-\mu_h)\right|
 \leq \sum_{h=1}^t|\mu_{h-1}-\mu_h|
 \leq 4t\delta_k .
\]
Taking \(Y=1\) gives~\eqref{eq:presence}. For \(Y=X_{ab}\), the product \(X_{ab}Z_R\) equals one precisely when the images of all edges of \(R\) are present and the images of \(a,b\) cross in \(D\). Hence \(\av[X_{ab}Z_R]=\Pr(Z_R=1,X_{ab}=1)\) and \(\av X_{ab}=\Pr(X_{ab}=1)\), giving~\eqref{eq:replace}.
\end{proof}

Let \(\mathcal P(Q)\) be the set of unordered pairs of independent edges of \(Q\), and put
\[
 P_Q:=P_{E(Q)},\qquad
 S_Q=\sum_{\{a,b\}\in\mathcal P(Q)}p_ap_b .
\]

\begin{lemma}\label{lem:score}
Let \(m=|E(Q)|\geq 2\). For each choice of clones, count the pairs \(\{a,b\}\in\mathcal P(Q)\) whose images are both present in \(B\) and cross in \(D\). The expected number of such crossings satisfies
\begin{equation}\label{eq:key}
 \sum_{\{a,b\}\in\mathcal P(Q)}\av X_{ab}
 \leq W(Q,p)+\frac{8m\delta_k S_Q}{P_Q}.
\end{equation}
\end{lemma}
\begin{proof}
Put \(Z=Z_{E(Q)}\). Applying~\eqref{eq:presence} to all \(m\) edges gives \(\av Z\leq P_Q+4m\delta_k\). For a fixed independent edge pair \(a,b\), put \(R=E(Q)\setminus\{a,b\}\). A crossing already requires both edges to be present, so \(ZX_{ab}=Z_R X_{ab}\). Since \(P_R=P_Q/(p_ap_b)\),~\eqref{eq:replace} gives
\[
 \left|\av[Z X_{ab}]-\frac{P_Q}{p_ap_b}\av X_{ab}\right|
 \leq 4(m-2)\delta_k .
\]
Multiplying by \(p_ap_b\) makes the coefficient of \(\av X_{ab}\) the same for every pair. When \(Z=1\), the image of every edge of \(Q\) is present in \(B\). Restricting \(D\) to the chosen clones and these edges gives a good drawing of \(Q\), so its weighted score is at most \(W=W(Q,p)\). Summing over \(\mathcal P(Q)\) and using the bounds~\eqref{eq:presence} and~\eqref{eq:replace} from Lemma~\ref{lem:replace} gives
\[
\begin{aligned}
 P_Q\sum_{\{a,b\}\in\mathcal P(Q)}\av X_{ab}
 &\leq \sum_{\{a,b\}\in\mathcal P(Q)}p_ap_b
 \bigl(\av[ZX_{ab}]+4(m-2)\delta_k\bigr)\\
 &= \av\!\left[Z\sum_{\{a,b\}\in\mathcal P(Q)}p_ap_bX_{ab}\right]+4(m-2)\delta_k S_Q\\
 &\leq W(P_Q+4m\delta_k)+4(m-2)\delta_k S_Q\\
 &\leq WP_Q+8m\delta_k S_Q ,
\end{aligned}
\]
where \(W\leq S_Q\).
\end{proof}

\FloatBarrier
\subsection{The upper bound in Theorem~\ref{thm:blow}}

\begin{proof}
Fix \(B,D\) as above. To count crossings involving four distinct parts, take \(Q=T\) and assign each vertex \(i\) of \(T\) to \(V_i\). As we had observed earlier, every crossing on four distinct parts is selected with probability \(k^{-4}\). Thus the number of such crossings divided by \(k^4\) is
\[
 \sum_{\{a,b\}\in\mathcal P(T)}\av X_{ab}\leq W(T,p)+o(1),
\]
where the inequality follows from Lemma~\ref{lem:score}, since \(S_T\) is bounded and \(\delta_k/P_T\to0\). If \(T\) has only one edge, then it is still true since the sum is empty.

For the other two types of crossings, take \(Q=K_{2,2}\), choosing \(x_1,x_2\) in \(V_i\) and \(y_1,y_2\) in \(V_j,V_\ell\), respectively. Put \(e=ij\), \(f=i\ell\), allowing \(j=\ell\). Let \(X_1,X_2\) indicate crossings of the two respective matchings \(
\{x_1y_1,x_2y_2\}\), \(\{x_1y_2,x_2y_1\}\).
Each matching has weight \(r=p_ep_f\), so \(P_Q=r^2\) and \(S_Q=2r\). A four-cycle has at most one crossing, giving \(W(Q,p)\leq r\). By Lemma~\ref{lem:score},
\[
 Y:=\av[X_1+X_2]\leq r+64\delta_k/r .
\]

Applying~\eqref{eq:presence} to the two edges of a matching bounds the probability that both are present by \(r+8\delta_k\). Thus \(Y\leq 2r+16\delta_k\). Combining the two bounds gives
\[
 Y\leq r+\min\{64\delta_k/r,r\}+16\delta_k
 \leq r+8\sqrt{\delta_k}+16\delta_k=r+o(1),
\]
since the minimum is at most the geometric mean and \(\delta_k\to0\).

We now use this bound on \(Y\) to count crossings in \(D\). For fixed \(i,j,\ell\), let \(N\) be the number of ordered quadruples \((x_1,x_2,y_1,y_2)\) of distinct clones with \(x_1,x_2\in V_i\), \(y_1\in V_j\) and \(y_2\in V_\ell\). All these quadruples are equally likely, so \(NY\) is the sum of \(X_1+X_2\) over all \(N\) quadruples. Each position has at most \(k\) choices, so \(N\leq k^4\) and hence
\[
 \frac{NY}{k^4}\leq Y\leq r+o(1).
\]

If \(j\ne\ell\), each crossing between bundles \(e\) and \(f\) is counted twice in \(NY\), once for each ordering of the two clones in \(V_i\). Hence, for these bundles
\[
 \frac{NY}{2k^4}\leq \frac{r}{2}+o(1)=\frac{p_ep_f}{2}+o(1).
\]
If \(j=\ell\), the two clones in \(V_j\) can also be ordered either way, so \(NY\) counts each crossing within bundle \(e\) four times. Hence, in this case
\[
 \frac{NY}{4k^4}\leq \frac{r}{4}+o(1)=\frac{p_e^2}{4}+o(1).
\]
Let \(C_s(D)\) count the crossings in \(D\) involving exactly \(s\) parts. Since the error bounds are uniform in \(D\), we obtain
\begin{align*}
 \frac{\mc(B)}{k^4}
 &= \max_D \frac{C_4(D)+C_3(D)+C_2(D)}{k^4}\\
 &\leq W(T,p)
 +\frac12\sum_{\substack{\{e,f\}\subseteq E(T)\\ e,f\text{ share a vertex}}}p_ep_f
 +\frac14\sum_{e\in E(T)}p_e^2+o(1)\\
 &= W(T,p)+L(T,p)+o(1).\qedhere
\end{align*}
\end{proof}

\section{The unweighted counterexamples}
\begin{proof}[Proof of Theorem~\ref{thm:main}]
Sample \(H_k=B_k(F,w/32)\) with parts \(V_0,\ldots,V_6\). The eleven nonedges of \(F\) are
\[
 E(K_7)\setminus E(F)=\{02,\,03,\,05,\,06,\,12,\,13,\,14,\,16,\,24,\,36,\,46\}.
\]
We obtain \(G_k\) by adding edges to the sampled realisation of \(H_k\). For each pair \(ij\) listed above, we add each possible edge between \(V_i\) and \(V_j\) independently with probability \(q=k^{-1/50}\). Thus \(G_k=B_k(K_7,p)\), where \(p_e=w_e/32\) on \(F\) and \(p_e=q\) elsewhere.

To check Theorem~\ref{thm:blow}, fix one clone in each part before sampling. The probability that these seven clones span a copy of \(K_7\) in \(G_k\) is
\[
 \prod_{e\in E(K_7)}p_e
 =\left(\prod_{e\in E(F)}\frac{w_e}{32}\right)q^{11}
 =2^{-19}k^{-11/50},
\]
using Table~\ref{tab:edges}. Since \(\delta_k=k^{-12/50}\), the ratio in Theorem~\ref{thm:blow} is \(2^{19}k^{-1/50}\to0\). For \(H_k\) the product is the constant \(2^{-19}\), so the theorem applies to both graphs.

Let \(p^0\) agree with \(p\) on \(F\) and be zero on the eleven other edges of \(K_7\). Thus~\eqref{eq:lower} and Proposition~\ref{prop:weighted} give
\[
 W(F,w/32)\geq\frac{8160}{1024},
 \qquad W(K_7,p^0)\leq\frac{8153}{1024}.
\]
Fix a good drawing of \(K_7\) and consider increasing the eleven zero-weights to \(q\). Each crossing between one of these eleven edges and an edge \(f\) of \(F\) increases the score by \(qw_f/32\leq q\). A crossing between two of the eleven edges adds \(q^2\leq q\). The total increase is at most \(\binom{21}{2}q\). This bound holds for every good drawing, in particular for a drawing \(D\) attaining \(W(K_7,p)\). Hence
\[
 W(K_7,p)=S_p(D)\leq S_{p^0}(D)+\binom{21}{2}q
 \leq W(K_7,p^0)+\binom{21}{2}q.
\]

Next, by the definition of \(L\) on page~\pageref{def:L}, the terms of \(L(K_7,p)\) involving only edges of \(F\) sum to \(L(F,w/32)\). Each remaining term contains a factor \(q\), and the number of terms is fixed, so
\[
 L(K_7,p)=L(F,w/32)+O(q).
\]

Next, for each sufficiently large \(k\), fix a realisation of \(G_k\) satisfying the estimate in Lemma~\ref{lem:disc}. This also fixes \(H_k\), which also satisfies the estimate in Lemma~\ref{lem:disc} because its ten bundles are unchanged.

Applying the proof of Theorem~\ref{thm:blow} to these realisations and using the bounds above gives
\[
\begin{aligned}
 \frac{\mc(H_k)}{k^4}
 &= W(F,w/32)+L(F,w/32)+o(1)
 &&\geq \frac{8160}{1024}+L(F,w/32)-o(1),\\
 \frac{\mc(G_k)}{k^4}
 &= W(K_7,p)+L(K_7,p)+o(1)
 &&\leq \frac{8153}{1024}+L(F,w/32)+o(1),
\end{aligned}
\]
where the terms of order \(q\) in the second bound tend to zero. Subtracting the second bound from the first and multiplying by \(k^4\) gives
\[
 \mc(H_k)-\mc(G_k)
 \geq \left(\frac{8160-8153}{1024}-o(1)\right)k^4
 =\left(\frac{7}{1024}-o(1)\right)k^4
 >\frac{k^4}{200}
\]
for all sufficiently large \(k\).

We next bound the number of edges added between these realisations. For each of the eleven pairs \(ij\in E(K_7)\setminus E(F)\), let \(m_{ij}\) be the number of edges between \(V_i\) and \(V_j\) in \(G_k\). The entries of \(A_{ij}\) sum to \(m_{ij}\). Taking \(M\) to be the all-ones matrix in Lemma~\ref{lem:disc} and using \(p_{ij}=q\) gives
\[
 \left|\frac{m_{ij}}{k^2}-q\right|
 =\left|\frac{1}{k^2}\sum_{x\in V_i,\,y\in V_j}
       \bigl(A_{ij}(x,y)-q\bigr)\right|\leq\delta_k.
\]
Thus \(m_{ij} \leq k^2(q+\delta_k)\) edges are added per bundle. Summing over the eleven bundles gives
\[
 |E(G_k)\setminus E(H_k)|
 \leq 11k^2(q+\delta_k)\leq 12k^2q=12k^{2-1/50},
\]
where we have used that \(11\delta_k\leq q\) for all sufficiently large \(k\).

Finally, we consider adding a single edge. List the added edges in any order as \(e_1,\ldots,e_m\), where \(1\leq m\leq 12k^{2-1/50}\). Put \(J_0=H_k\) and \(J_i=J_{i-1}+e_i\), so \(J_m=G_k\). The individual differences \(\Delta_i=\mc(J_{i-1})-\mc(J_i)\) may have either sign, but their sum,
\[
 \sum_{i=1}^m\Delta_i=\mc(H_k)-\mc(G_k)\geq k^4/200.
\]
Some difference is at least the average, so for some \(i\),
\[
 \Delta_i\geq \frac{k^4}{200m}
 \geq\frac{k^4}{2400k^{2-1/50}}
 =\frac{k^{2+1/50}}{2400}.
\]
Taking \(J=J_{i-1}\) and \(e=e_i\) proves the last assertion.
\end{proof}

Both graphs have \(7k\) vertices. On average, \(H_k\) has \(179k^2/32\) edges and \(G_k\) has a further \(11k^{2-1/50}\) edges. Our results give no explicit threshold for \(k\), leaving open whether this construction yields a counterexample small enough to verify computationally.

\FloatBarrier

\section*{Funding}
This research did not receive any specific grant from funding agencies in the public, commercial, or not-for-profit sectors.

%\section*{Data availability}

\section*{Declaration of generative AI use}
The author used OpenAI's ChatGPT and Codex to develop proof strategies. The tools also assisted with drafting and revising the manuscript. The author takes full responsibility for the content, accuracy, originality and integrity of the manuscript, including all material produced with AI assistance.

\bibliographystyle{elsarticle-num}
\bibliography{references}
\end{document}